\documentclass[11pt]{article}
\usepackage[T1]{fontenc}
\usepackage[margin=1in]{geometry}
\usepackage{amsmath,amssymb,amsthm}
\usepackage{newtxtext}
\usepackage{microtype,graphicx,booktabs,placeins}
\usepackage[round]{natbib}
\usepackage{xcolor}
\usepackage{hyperref}
\hypersetup{colorlinks=true,allcolors=blue!55!black,pdftitle={Sharp Minimax Rates for Learning Lipschitz Operators under Product Measures},pdfauthor={Yi Liu}}
\newtheorem{theorem}{Theorem}
\newtheorem{proposition}[theorem]{Proposition}
\newtheorem{lemma}[theorem]{Lemma}
\newtheorem{corollary}[theorem]{Corollary}
\newcommand{\E}{\mathbb E}
\newcommand{\R}{\mathbb R}
\newcommand{\cY}{\mathcal Y}
\newcommand{\cF}{\mathcal F_{B,L}}
\newcommand{\cI}{\mathcal I_k}
\newcommand{\op}{\mathrm{op}}
\newcommand{\HS}{\mathrm{HS}}
\newcommand{\Lip}{\operatorname{Lip}}
\newcommand{\dist}{\operatorname{dist}}
\newcommand{\tr}{\operatorname{tr}}
\newcommand{\norm}[1]{\left\lVert #1\right\rVert}
\newcommand{\risk}{\mathcal R_m}
\title{Sharp Minimax Rates for Learning Lipschitz Operators\\under Product Measures}
\author{Yi Liu\\York University\\\texttt{yliu42@yorku.ca}}
\date{}
\begin{document}
\maketitle
\begin{abstract}
We study how many point evaluations determine a Lipschitz map between Hilbert spaces to a given prediction accuracy. The maps are bounded, and the input laws are known, with independent Gaussian or uniform coordinates and variances of order \(j^{-\tau}\), \(\tau>1\). With \(m\) iid training inputs, full responses, a fixed total noise bound and output dimension \(q\), we prove that the minimax root mean squared prediction error has order
\((\log m)^{-(\tau+1)/2}\sqrt{q\wedge\log m}\), uniformly up to infinite output dimension. Scalar responses and fields of unrestricted dimension thus give different exponents at the same total noise variance. Optimally placed deterministic evaluations have error of order \((\log m)^{-(\tau-1)/2}\) for every output dimension. A weighted Hermite series attains the iid rate. Bounds on the operator norm and rank of the derivative control its truncation error. Uncertainty about the images of unobserved tensor features gives a matching lower bound even for noiseless observations at jointly randomized nonadaptive sites. Numerical examples illustrate the effect of unobserved tensor directions and the prediction error of the series estimator with noisy labels.
\end{abstract}

\section{Introduction}
Many simulators turn one function into another. A permeability field determines a pressure, and an initial state determines a later one. When a run is expensive, one fits a cheaper map to a limited number of runs, using neural networks \citep{deeponet}, principal components combined with neural networks \citep{bhattacharya}, random features \citep{nelsen} or kernels \citep{batlle}. Often the only structure known in advance is stability: responses are bounded, and nearby inputs have nearby responses. This paper studies the prediction error attainable from a given number of runs when nothing else is assumed about the response, for scalar responses and for whole fields.

In finite dimension the rates are classical. A Lipschitz function of \(d\) variables can be learned from \(m\) noisy observations with root mean squared error of order \(m^{-1/(2+d)}\) \citep{stone}, and metric entropy determines minimax rates for general classes \citep{yangbarron}. A random function has no fixed dimension. Its principal component variances decay, often like a power \(j^{-\tau}\). Covering \(k\) coordinates to a fixed relative precision takes a number of points exponential in \(k\), so \(m\) observations resolve about \(\log m\) coordinates, and prediction errors are powers of \(\log m\). The power depends on \(\tau\), on the output dimension and on the choice of training inputs.

For example, take \(\tau=2\), so that the standard deviation of the \(j\)-th coordinate is of order \(1/j\), and suppose that the training inputs are independent draws from the law of the test input. If the response is a number, the best possible root mean squared error is of order \((\log m)^{-3/2}\). If it is a field with at least \(\log m\) components, with the same bound on its norm and the same total noise variance, the order is \((\log m)^{-1}\). In between, \(\sqrt{\log m}\) components give \((\log m)^{-5/4}\). If the training inputs are instead placed in advance to cover the input law as well as possible, the error against the worst target is of order \((\log m)^{-1/2}\) for numbers and fields alike. 

For training sites \(x_1,\ldots,x_m\) fixed in advance, the worst-case function can depend on the sites. For example, \(x\mapsto\min_i\|x-x_i\|\), truncated at a constant, vanishes at every site. Its mean squared size depends on how accurately \(m\) points quantize the input law. For iid sites, we average the error for each fixed function before taking the worst case. Sample averages can then estimate the function's orthogonal series coefficients. Output dimension enters through the derivative. Wherever a scalar Lipschitz function is differentiable, its squared directional derivatives sum to a finite value over an orthonormal input basis. A vector-valued map can vary at the same speed in many such directions if their images are orthogonal. Their number affects the rate until it reaches the order of the logarithm of the sample size.

For product input laws with variances of order \(j^{-\tau}\), \(\tau>1\), known coordinate laws and basis, and full responses of dimension \(q\), we prove that the minimax root mean squared error with \(m\) iid inputs is of order
\[
   (\log m)^{-(\tau+1)/2}\sqrt{q\wedge\log m},
\]
uniformly in \(q\) up to infinity. Theorem~\ref{th:main} states this together with the order \((\log m)^{-(\tau-1)/2}\) for deterministic sites. The proof has three parts. First, for the iid upper bound we use one projection estimator in every output dimension (Proposition~\ref{prop:upper}). Slowing the growth of the truncation weights at high coordinate indices controls the approximation error uniformly in \(q\). The same estimator adapts to an unknown low-dimensional output subspace (Corollary~\ref{cor:rank}). Second, for the lower bound we form a tensor from two trigonometric functions in each of \(k\) coordinates (Proposition~\ref{prop:lower}). Its \(2^k\) components are orthogonal, and its derivative has operator norm one. Random linear combinations of the components give the desired number of output directions. A distance cutoff ensures a global Lipschitz bound for each draw. A local derivative estimate bounds the probability that the cutoff changes a projected label at a prescribed site. The bound holds for every nonadaptive joint design, even with noiseless full responses. Third, for deterministic sites, the upper and lower bounds follow from quantization (Proposition~\ref{prop:fixed}). Section~\ref{sec:model} sets up the problem and states the theorem, Section~\ref{sec:related} discusses related work, and Sections~\ref{sec:series}--\ref{sec:fixed} develop the arguments. The appendix gives the proofs.

\section{Setting and main result}\label{sec:model}
Identify the input space with the real sequence space \(\ell^2\) through the known covariance basis. Write \(X_j=\sqrt{\lambda_j}Z_j\), where the standardized variables \(Z_j\) are independent, have mean zero and variance one, and
\[
  a j^{-\tau}\leq\lambda_j\leq b j^{-\tau},\qquad 0<a\leq b<\infty .
\]
Then \(X\in\ell^2\) almost surely. Write \(\mu\) for its law. The target is the whole operator with squared prediction norm
\(\|F\|_\mu^2=\int\|F(x)\|_{\cY}^2\,d\mu(x)\), where \(\cY\) is separable. We use
\[
 \cF=\{F:\ell^2\to\cY:\ \sup_x\|F(x)\|\leq B,\quad
                \|F(x)-F(x')\|\leq L\|x-x'\|\ \text{for all }x,x'\}.
\]
Throughout, \(a,b,\tau,B,L\) and a bound \(\sigma^2<\infty\) on total noise variance are fixed. All observations are \(Y_i=F(X_i)+\xi_i\). The errors are independent of the inputs and of one another, centered, with \(\E\|\xi_i\|^2\leq\sigma^2\). The assertions hold for each such fixed noise law, including noiseless data. The upper bounds also apply to errors that are conditionally independent and centered given the inputs with the same conditional second-moment bound.

For each design law we measure risk by
\[
          \inf_{\widehat F}\ \sup_{F\in\cF}
                \big(\E\|\widehat F-F\|_\mu^2\big)^{1/2},
\]
where the infimum ranges over measurable predictors. Expectations include design, noise and any private randomness of the predictor. In \(\risk^{\mathrm{iid}}\), \(X_i\) are iid from \(\mu\). In \(\risk^{\mathrm{fix}}\), also take an infimum over deterministic lists of \(m\) sites in \(\ell^2\), allowing repetitions. Finally \(\risk^{\mathrm{rand}}\) optimizes over joint laws of the list independent of the operator and errors. A common alternative loss takes the expectation of \(\|\widehat F-F\|_\mu\) without squaring. The upper bounds pass directly to this loss. The construction for the lower bound controls the radius of each alternative, so the two losses have the same rates.

The results also cover a wider class of product laws. Write \(H_j\) for the continuous distribution function of \(Z_j\) and \(\Phi\) for the standard normal distribution function. Define \(T_j=H_j^{-1}\circ\Phi\) using the generalized quantile on \((0,1)\), and assume
\begin{equation}\label{eq:transport}
  \sup_j\Lip(T_j)\leq A,\qquad \sup_j\Lip(H_j)\leq M
\end{equation}
for finite \(A,M\). The rate constants may depend on \(A,M\). In physical units, coordinatewise transport from the Gaussian law with the same variances multiplies distances by at most \(A\). The second inequality controls the change of scale when a block of physical coordinates is mapped to independent uniform angles. For a standard normal coordinate, \(T_j(t)=t\). For a coordinate uniform on \([-\sqrt3,\sqrt3]\), \(T_j(t)=\sqrt3(2\Phi(t)-1)\), and \(H_j\) is affine on the support. Either law can be used in each coordinate. The upper bounds require only the first inequality in \eqref{eq:transport}, and the lower bounds only the second.

\begin{theorem}[Rate comparison]\label{th:main}
Let \(X\) have independent coordinates with known centered Gaussian or uniform laws in a known orthonormal basis, with variances \(\lambda_j\asymp j^{-\tau}\), \(\tau>1\). Let \(F\) range over maps with Lipschitz constant at most \(L>0\) and supremum norm at most \(B>0\), taking values in a real Hilbert space of dimension \(q\in\{1,2,\ldots,\infty\}\). Observe \(m\) full responses with independent centered additive noise, independent of the sites, with total second moment at most \(\sigma^2\) uniformly in \(q\). With \(s=\log(em)\), independent sites drawn from the test law and optimally placed deterministic sites have respective minimax root mean squared errors
\[
 \risk^{\mathrm{iid}}(q)\asymp s^{-(\tau+1)/2}\sqrt{q\wedge s},
 \qquad
 \risk^{\mathrm{fix}}(q)\asymp s^{-(\tau-1)/2}.
\]
The bounds hold for all sufficiently large \(m\), uniformly in \(q\). The iid rate also holds when optimizing over all jointly randomized nonadaptive designs, including in the noiseless experiment.
\end{theorem}

Here \(q\wedge s=\min\{q,s\}\). Both comparisons also hold for expected \(L^2\) error. The response norm is the Hilbert norm, with a common bound \(B\) on the whole response as \(q\) varies, and each evaluation returns all \(q\) coordinates.

\citet[Theorems 2.9 and 2.10]{amp} study bounded Lipschitz operators under general product-coordinate conditions, allowing both Hilbert-valued Gaussian errors and white noise with additional output regularity. For algebraic decay at fixed positive noise, their lower and upper bounds on expected \(L^p\) error have respective orders
\[
   \exp(-C\sqrt{\log m}) \quad\text{and}\quad
       (\log m/\log\log m)^{-(\tau-1)/2}.
\]
Their discussion of fixed sites and optimized iid designs proposes exponent \(\tau/2\). For the product laws of Theorem~\ref{th:main} and \(L^2\) prediction, this is the unrestricted-output randomized exponent. Deterministic sites have exponent \((\tau-1)/2\). Our main contribution is the transition at \(q\asymp\log m\), with an iid upper bound and a matching lower bound for every nonadaptive joint design, even with noiseless full responses.

\section{Related work}\label{sec:related}
For functional data, \citet{meister} obtains logarithmic regression rates under metric entropy assumptions, optimizing over design distributions in the parameter class; in our problem the test law is fixed. \citet{mas} proves minimax lower bounds at a fixed input from small ball probabilities, whereas we study integrated prediction error. Under source and eigenvalue conditions, regularized least squares attains optimal rates in reproducing kernel Hilbert spaces, including vector-valued ones \citep{caponnetto}, and approximate Lipschitz extension yields risk bounds in metric spaces that adapt to the intrinsic dimension of the data \citep{gottlieb}. \citet{dehoop} study linear operators that are diagonal in a known basis. \citet{liu} obtain neural estimation bounds under low-dimensional structure. For holomorphic maps, \citet{hoang} establish algebraic minimax rates.

Hermite expansions under Gaussian measures underlie weighted integration spaces \citep{irrgeher} and sparse approximation of lognormal parametric equations \citep{bachmayr}. For Gaussian inputs, \citet[Theorem 2.11]{agm} place Lipschitz operators in Gaussian Sobolev spaces. Their Hilbert--Schmidt derivative bound has a \(\sqrt q\) factor for finite output dimension and uses square-summable directional weights for infinite output dimension. They analyze weighted Hermite approximation, and their Theorem 4.4 characterizes the optimal recovery error on the Gaussian Sobolev ball from general, possibly adaptive, linear information. Here the basis and coordinate laws are known. We combine their derivative bounds using Hermite weights chosen by sample size to obtain the sharp order uniformly in \(q\) from noisy full point evaluations. \citet{krieg} relate function values to linear information for \(L_2\) approximation. \citet[Theorem 2.12]{kovachki} give a polylogarithmic lower bound for sampling widths of smooth functionals under Gaussian input, and \citet{lanthaler} derives bit-complexity bounds from the metric entropy of Lipschitz operators, including an embedding of a finite uniform cube in the product input law. For finite-dimensional scalar regression under isotropic log-concave laws, \citet{bizeul} analyze polynomial projection and use random multilinear polynomials in their entropy lower bounds. Our tensor construction gives a noiseless point-sample lower bound uniform in the output dimension for infinite-dimensional inputs with decaying variances.

Output covariance decay also governs a source of approximation error for PCA-Net \citep{pcanet}. Hermite-PCA estimates the input and output spaces and accounts for their approximation errors \citep{hermitepca}. Our deterministic-site rates rest on quantization of the input law, which for Gaussian measures is linked to small ball probabilities \citep{dereich} and has known sharp asymptotics \citep{quant}.

\section{Random samples and spectral approximation}\label{sec:series}
Consider first a Gaussian design. In standardized coordinates \(g_j=x_j/\sqrt{\lambda_j}\), let \(h_n\) be the probabilists' Hermite polynomial of degree \(n\) normalized to unit Gaussian \(L^2\) norm. Write \(h_\nu(g)=\prod_j h_{\nu_j}(g_j)\) for a nonnegative integer sequence \(\nu\) with finite support. These products form an orthonormal basis. For the product laws in \eqref{eq:transport}, compute the standardized coordinates by
\[
             g_j=\Phi^{-1}\!\big(H_j(x_j/\sqrt{\lambda_j})\big).
\]
They are independent standard normals under \(\mu\). Values of the estimator on a null set where a coordinate transform is infinite can be assigned zero. In particular, the learner can compute every retained feature from the observed input.

The coefficient of \(h_\nu\) is the vector \(f_\nu=\E[F(X)h_\nu(g)]\). On a finite set of indices \(I\), use its sample estimate
\begin{equation}\label{eq:est}
 \widehat f_\nu=m^{-1}\sum_{i=1}^m Y_i h_\nu(g_i),\qquad
 \widehat F_I(x)=\sum_{\nu\in I}\widehat f_\nu h_\nu(g).
\end{equation}
Here \(g_i\) denotes the whole transformed input of observation \(i\). Each coefficient estimate is unbiased. Boundedness of the operator gives
\begin{equation}\label{eq:bv}
 \E\|\widehat F_I-F\|_\mu^2
 \leq \sum_{\nu\notin I}\|f_\nu\|^2+(B^2+\sigma^2)|I|/m .
\end{equation}
For this expected integrated loss, orthogonality removes all cross terms between distinct coefficient errors. This calculation needs only a second moment of each normalized basis function, even on an unbounded Gaussian input space.

\subsection{The retained coefficients}
Fix an integer \(k\geq1\) and \(\beta=(\tau-1)/2>0\). Assign one unit of polynomial degree in coordinate \(j\) the weight
\[
 w_j=
 \begin{cases}
 (j/k)^\tau,&j\leq k,\\
 (j/k)^\beta,&j>k ,
 \end{cases}
 \qquad
 \cI=\{\nu:\ \textstyle\sum_j w_j\nu_j\leq k\}.
\]
A coordinate above \(k\) can still appear in the expansion. The cutoff excludes even a single degree only once \(w_j>k\). For a field, dropping all coordinates above \(k\) can cost \(\sum_{j>k}\lambda_j\), of the order of the fixed-design squared error when \(k\asymp\log m\). Reducing their spectral weights keeps enough low-degree terms to improve on this error.

\begin{proposition}[A dimension-uniform series bound]\label{prop:upper}
Under the first bound of \eqref{eq:transport}, there are constants \(C_0,C_1\) depending only on \(b,\tau,A\) such that \(|\cI|\leq e^{C_0 k}\) and
\[
 \sup_{F\in\cF}\E\|\widehat F_{\cI}-F\|_\mu^2
 \leq C_1 L^2 k^{-(\tau+1)}(q\wedge k)
            +(B^2+\sigma^2)e^{C_0 k}/m .
\]
\end{proposition}

To see why \(q\) appears, first suppose the operator is smooth and depends on finitely many physical Gaussian coordinates. The expected squared norm of the derivative in input direction \(j\), in standardized units, is \(\sum_\nu\nu_j\|f_\nu\|^2\). It is at most \(L^2\lambda_j\). Dividing each directional energy by \(\lambda_j\) and summing gives the expected squared Hilbert--Schmidt norm of the derivative in physical units. In \(q\) output dimensions this is at most \(q L^2\), since every singular value is at most \(L\). For transported inputs both estimates acquire a factor \(A^2\). Appendix~\ref{app:upper} proves the constraints for Lipschitz maps and infinite sequences.

Let \(e_j=\sum_\nu\nu_j\|f_\nu\|^2\). Since every omitted index has weighted degree greater than \(k\),
\[
  \sum_{\nu\notin\cI}\|f_\nu\|^2
  \leq k^{-1}\sum_j w_j e_j
  \leq \frac{A^2 L^2}{k}
        \min\left\{q\sup_j w_j\lambda_j,\ \sum_j w_j\lambda_j\right\}.
\]
The weights make \(w_j\lambda_j\) at most \(b k^{-\tau}\) for each \(j\), while their sum is of order at most \(k^{1-\tau}\). This single estimate gives the smaller of the rank bound and the sum of the directional bounds. For fixed \(q\) it gains a full power of \(k\) in squared error relative to unrestricted Hilbert output.

There are exponentially many retained terms on the \(k\) scale. Indeed, the count is bounded by \(e^k\prod_j(1-e^{-w_j})^{-1}\). The logarithms of the first \(k\) factors sum to \(O(k)\) by comparison with \(\sum_{j\leq k}\log(k/j)\). Since \(\beta>0\), the remaining factors also contribute \(O(k)\) to the log count. Choosing \(k=\lfloor(\log m)/(2C_0)\rfloor\) for sufficiently large \(m\) makes the sampling contribution \(O(m^{-1/2})\) to squared error. This proves the random-design upper rate. The estimator uses \(\tau\) and the coordinate laws. Its choice of terms is the same for a scalar and for a field, and no covariance estimate for the output is required.

\subsection{Operators with low-dimensional outputs}
A field can take values in an unknown low-dimensional subspace of a much larger space. The series estimator exploits this structure even when the observation noise takes values in the entire output space. To describe the approximation error, write \(\gamma_1\geq\gamma_2\geq\cdots\) for the eigenvalues of the covariance of \(F(X)\), padding a finite list with zeros. The covariance is trace class since \(F\) is bounded.

\begin{corollary}[Unknown output subspace]\label{cor:rank}
For every \(F\in\cF\), the estimator of Proposition~\ref{prop:upper} satisfies
\[
 \E\|\widehat F_{\cI}-F\|_\mu^2
 \leq \inf_{0\leq r\leq q}\left\{C_1 L^2 k^{-(\tau+1)}(r\wedge k)
                              +\sum_{\ell>r}\gamma_\ell\right\}
             +(B^2+\sigma^2)e^{C_0 k}/m ,
\]
where the infimum ranges over finite integers. If the possible operators have images in affine subspaces of dimension at most \(r\geq1\), with arbitrary unknown subspace for each operator, their iid minimax root error is of order \(s^{-(\tau+1)/2}\sqrt{r\wedge s}\) for \(r\leq q\).
\end{corollary}

To verify the inequality, take the projection onto the first \(r\) output covariance eigenvectors in the proof of Proposition~\ref{prop:upper}. The omitted coefficients inside that subspace obey the rank-\(r\) approximation bound. In the orthogonal complement their total squared norm is at most the sum of the remaining covariance eigenvalues because the constant coefficient always belongs to \(\cI\). Adding the two squared errors and applying \eqref{eq:bv} proves the claim. For an affine image of dimension \(r\) the covariance tail vanishes. A fixed embedded copy of \(\R^r\) already gives the corresponding lower bound by Proposition~\ref{prop:lower}.

The projection in this argument is used only to bound the bias. All coefficients are estimated in the original output coordinates. For example, if every field is an unknown offset plus a multiple of an unknown unit vector, the prediction guarantee is the scalar rate even when the offset, the direction and the scalar function are all unknown. If the field contains a small residual outside a dominant subspace, the sum of its residual variances bounds the additional squared approximation error.

\section{The output dimension in the lower bound}\label{sec:lower}
In a minimax lower bound for random design the operator is chosen before the sites are drawn. We place a prior on maps depending only on \(x_{k+1},\ldots,x_{2k}\). In this block the standard deviations are comparable to \(k^{-\tau/2}\). Under the test law we can convert the block into independent angles uniform on \([0,2\pi]\) by multiplying the coordinate distribution functions by \(2\pi\). The map from \(x\) to the angle vector has Lipschitz constant at most \(Ck^{\tau/2}\).

For \(t\in\R^k\) let
\begin{equation}\label{eq:tensor}
  v(t)=\bigotimes_{j=1}^k(\cos t_j,\sin t_j)\in\R^D,\qquad D=2^k.
\end{equation}
The tensor has unit norm. Differentiating each factor in turn replaces it by its orthogonal unit tangent, giving \(k\) orthonormal derivative columns. Under independent uniform angles, \(\E[v(t)v(t)^\top]=I_D/D\). If \(P\) projects onto the span of \(m\) training features, averaging over an independent test angle gives
\begin{equation}\label{eq:unseen}
 \E_t\|(I-P)v(t)\|^2=1-\operatorname{rank}(P)/D.
\end{equation}
When \(D\geq 8m\), most of the squared norm lies outside the sampled span on average, wherever the sites are placed.

Suppose first that \(\cY\) contains \(\R^D\), and let \(U\) be a uniformly random orthogonal transformation of \(\R^D\). On observing \(Uv(t_i)\), the learner knows \(U\) on the span of the sampled tensors. Precomposing \(U\) with reflection through this span fixes every label and reverses the unobserved part. The conditional mean of that part is zero, and \eqref{eq:unseen} is its integrated squared error. Multiplying the response by a constant times \(k^{-\tau/2}\) gives a bounded \(L\)-Lipschitz operator in physical coordinates. This gives the infinite-output lower exponent by itself. It uses \(2^k\) outputs. To identify the transition at \(k\) outputs we must reduce the dimension of the response while retaining uncertainty about the response off the observed span.

To keep only a few output directions, take \(d=q\wedge k\) rows of independent standard Gaussian coefficients, arranged as a \(d\)-by-\(D\) matrix \(G\). The map \(t\mapsto Gv(t)\) has typical squared norm \(d\). Its derivative at any prescribed point is a \(d\)-by-\(k\) standard Gaussian matrix. Its typical operator norm is of order \(\sqrt{k}\) for \(d\leq k\). Dividing a typical value by this derivative scale gives \(\sqrt{d/k}\). This is precisely the dimension factor needed, but the function class imposes the Lipschitz bound at \emph{every} point.

\begin{lemma}[A bounded Lipschitz version of the tensor map]\label{lem:repair}
For \(1\leq d\leq k\), one can construct from \(G\) a measurable random map \(h_G:\R^k\to\R^d\) of norm at most \(8\sqrt d\) and Lipschitz constant at most \(C\sqrt{k}\), with universal \(C\). Let \(\pi\) project onto the ball of radius \(8\sqrt d\). At every deterministic \(t\),
\[
 \mathbb P_G\{h_G(t)\ne\pi(Gv(t))\}\leq e^{-8k}.
\]
\end{lemma}

The probability bound in Lemma~\ref{lem:repair} is uniform in the prescribed site. Conditioning on a nonadaptive design and taking a union bound gives agreement at all \(m\) sites with probability at least \(1-me^{-8k}\). The distance cutoff in the proof bounds the Lipschitz constant globally for every realization of \(G\).

\begin{proposition}[Random-design lower bound]\label{prop:lower}
Suppose every \(H_j\) has Lipschitz constant at most \(M\). Let \(k=\lceil\log_2(8m)\rceil\) and \(d=q\wedge k\). For any nonadaptive joint design independent of the unknown map, the minimax error under either loss in Section~\ref{sec:model} is at least \(c\,k^{-\tau/2}\sqrt{d/k}\) for all sufficiently large \(m\). The constant and threshold depend only on \(a,\tau,B,L,M\).
\end{proposition}

To prove the proposition, give the learner noiseless values \(Gv(t_i)\). Given the sites and labels, the projections of the rows of \(G\) onto the orthogonal complement of the observed span remain independent standard Gaussians there. By \eqref{eq:unseen}, the squared error is at least \(d(1-m/D)\) for predicting \(Gv(t)\). Projecting the labels radially gives, with high probability, the labels of \(h_G\) at all training sites. At a test point the radial projection makes a small mean squared change, and the Lipschitz cutoff has a still smaller error bound. The squared error is thus at least a constant fraction of \(d\). Scaling by \(c k^{-(\tau+1)/2}\) accounts for the derivative in angles and the change from physical coordinates to angles. Appendix~\ref{app:lower} gives the details. A learner with noiseless labels can simulate the noisy observations, so the bound extends to noisy data. The argument also covers sites outside the support of \(\mu\).

For scalar responses, Appendix~\ref{sec:scalar} gives a second, geometric proof of the lower bound, based on disjoint bumps at random balls of the torus.

\section{Predetermined training sites}\label{sec:fixed}
For a list \(S\) of sites, let \(d(x,S)\) be the distance to its nearest member. Along any fixed unit output direction, take the scalar alternative
\[
    f_S(x)=\min\{B,Ld(x,S)\}.
\]
It vanishes on \(S\). Thus \(f_S\) and \(-f_S\) induce the same data law. The supremum over operators is taken for this particular \(S\), which lets the alternative depend on it.

\begin{proposition}[Quantization bounds]\label{prop:fixed}
For any \(m\) fixed sites, under the second condition in \eqref{eq:transport}, at least half of the test mass has distance at least \(c(\log(em))^{-(\tau-1)/2}\) from the sites. Under the first condition there are at most \(\sqrt m\) sites for which
\(\E d(X,S)^2\leq C(\log(em))^{1-\tau}\).
\end{proposition}

For the first assertion it suffices to inspect the \(k\) coordinates from \(k+1\) through \(2k\). A Euclidean ball of radius \(c\sqrt{k}\,k^{-\tau/2}\) in that block has probability exponentially small in \(k\), uniformly in its center. Taking \(k\) proportional to \(\log m\) bounds the total mass of \(m\) such balls. For the second assertion, scalar quantization of each of the first \(k\) coordinates gives a product code with exponentially many sites and squared distortion \(O(k^{1-\tau})\), including the trace of the omitted tail. These two calculations are given in Appendix~\ref{app:fixed}.

At each site in the code, average the responses of \(\lfloor m/|S|\rfloor\) independent evaluations. Predict at a new input by returning the average at its nearest site. Squared bias is bounded by \(L^2\E d(X,S)^2\). Integrated variance is at most \(\sigma^2/\lfloor m/|S|\rfloor\). With \(|S|\leq\sqrt m\), the variance is of smaller order than the distortion. Together with the two indistinguishable alternatives this proves the fixed-design assertion of Theorem~\ref{th:main}. For Gaussian inputs with regularly varying eigenvalues, \citet[Theorem 2.2]{quant} give the sharp root quantization asymptotic, including its leading constant. Here the quantization exponent yields the fixed-site prediction order for the stated product laws, with repeated evaluations to average the noise.

\subsection{Conditioning on the sampled sites}
The two rates in Theorem~\ref{th:main} lead to different guarantees for the same random training set. Consider noiseless observations and let \(S\) be \(m\) iid points from \(\mu\). After the sites have been revealed, nearest-neighbor interpolation has simultaneous squared-error bound \(\Delta(S)^2\) over \(\cF\), where
\[
             \Delta(S)^2=\int \min\{4 B^2,L^2d(x,S)^2\}\,d\mu(x).
\]
For each realized list, the two alternatives \(\pm f_S\) show that every estimator has worst-case root error at least \(\Delta(S)/2\). This follows from \(\min\{B,Ld\}\geq\frac12\min\{2B,Ld\}\) and identical observations on the list. Thus \(\Delta(S)\) measures how accurately that particular set determines the target, uniformly over the class.

In fact \(\E_S\Delta(S)^2\asymp s^{1-\tau}\). The lower bound follows immediately from Proposition~\ref{prop:fixed}, which applies to every list. To see the upper bound, partition the input space using nearest representatives from the product code in its second assertion, breaking ties by index. Let \(p\) be the mass of a region with representative \(z\). If the region contains training data, compare a test input \(X\) in it to the first training input \(X'\) in the same region. Conditional on a hit and on the test region, the two inputs are independent with that region's conditional law. Their expected squared distance is at most \(2\E[\|X-z\|^2\mid X\text{ in region}]\), by the variance identity. Summing the occupied-region contributions to \(\E_S\Delta(S)^2\) costs at most twice \(L^2\) times the code's distortion. The event that a given region is empty contributes at most \(4B^2p(1-p)^m\leq4B^2/(m+1)\) in expectation, and there are at most \(\sqrt m\) regions. Both terms obey the claimed bound.

Theorem~\ref{th:main} averages over the sites for each fixed target, then takes the supremum over targets. Taking the supremum after observing the sites gives the quantization rate.

\section{Numerical illustrations}\label{sec:num}
\subsection{Interpolating a tensor operator}
We isolate the unobserved span in \eqref{eq:unseen} using a finite tensor operator for which prediction error can be calculated exactly. Take independent uniform physical coordinates with \(\lambda_j=j^{-2}\). On the block \(k+1,\ldots,2k\), set \(F(x)=a_k Uv(t(x))\) with \(a_k=\sqrt{3\lambda_{2k}}/\pi\). Draw the unknown orientation \(U\) from Haar measure on \(O(2^k)\), independently of the inputs. On the input support the angle in coordinate \(j\) is \(\pi(1+x_j/\sqrt{3\lambda_j})\). Extending by the coordinate distribution function off the support gives a globally \(1\)-Lipschitz operator. The training labels are noiseless. Only the active block is needed to generate the data.

Both predictors receive the feature map and train on the same pairs. Minimum-norm least squares fits a matrix to the labels on the training span and sets its action on the orthogonal complement to zero. A second predictor uses the empirical feature--response moment and shrinks it by a scalar factor. Writing \(v_i=v(t(X_i))\), it returns
\[
       \frac{D}{m+D-1}\sum_{i=1}^m Y_i\langle v_i,v(t(x))\rangle .
\]
The integrated squared errors divided by \(a_k^2\), averaged over training inputs, are \(1-m/D\) and \((D-1)/(m+D-1)\) respectively for \(m\leq D\). Appendix~\ref{app:numeric} derives the formulas. Under the Haar prior the interpolant is the conditional mean. Precomposing \(U\) with reflection across the training span preserves the observed labels and reverses the unseen component.

\begin{figure}[htbp]
\centering
\includegraphics[width=.91\linewidth]{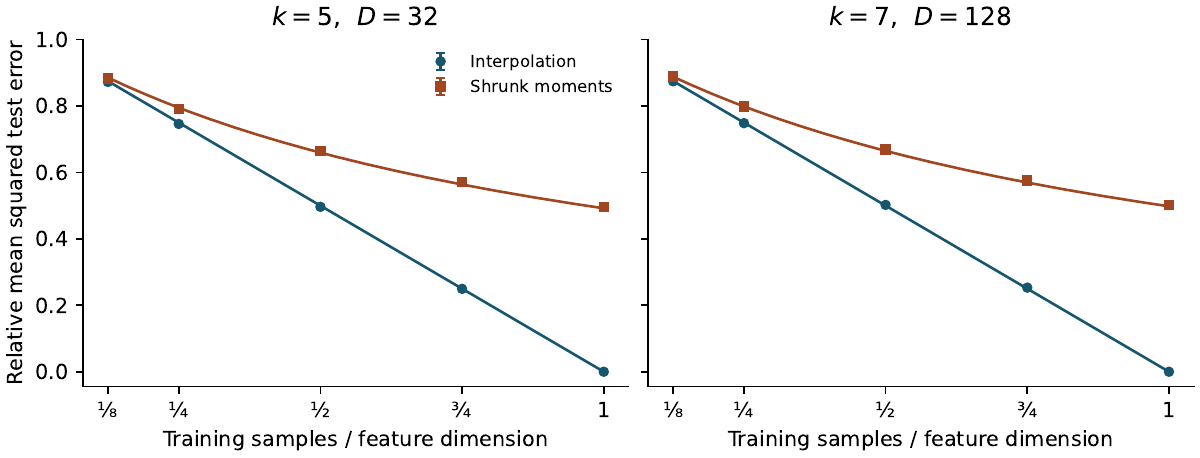}
\caption{Prediction of a tensor feature with an unknown Haar orthogonal orientation. Markers give squared test error divided by the squared response norm, averaged over 32 independent replications. Bars span two Monte Carlo standard errors on either side. Curves give the exact expectations for the two estimators.}\label{fig:tensor}
\end{figure}

Figure~\ref{fig:tensor} uses \(k=5,7\), with \(D=32,128\). In each replication a fresh operator and training inputs are drawn, and error is averaged over 256 independent test inputs. When half the feature directions have been observed, interpolation gives relative squared errors of \(0.496\) and \(0.502\), close to the exact value \(1/2\). The moment estimates give \(0.665\) and \(0.668\). Interpolation error vanishes when the sampled features span the space. The moment estimator still incurs error from the unequal eigenvalues of the empirical feature covariance.

\FloatBarrier
\subsection{Estimating an operator with Gaussian inputs and noisy labels}
We evaluate the estimator \eqref{eq:est} on a smooth bounded operator for which the two terms in \eqref{eq:bv} can be studied separately. The input \(X\) is Gaussian with \(\lambda_j=j^{-2}\), and the four output coordinates of \(F\) are
\[
 F_j(x)=\sqrt{\lambda_j}\sin(x_j/\sqrt{\lambda_j}),\qquad 1\leq j\leq4 .
\]
The derivative has operator norm at most one. We add independent \(N(0,0.2^2 I_4/4)\) errors to the responses and fix \(k=2\) throughout. The estimator fits all 28 tensor polynomials in \(\cI\) using the first eight input coordinates. The dictionary includes unused input coordinates and interactions absent from the additive operator.

\begin{table}[ht]
\centering
\caption{Integrated squared error for the 28-term Gaussian series estimator. The first row averages analytically over training inputs and noise. The second averages the exact test errors of 64 simulated training sets.}\label{tab:series}
\begin{tabular}{lrrrr}
\hline
Training samples & 128 & 512 & 2048 & 8192\\
\hline
Exact expectation & 0.18539 & 0.06682 & 0.03718 & 0.02977\\
Monte Carlo mean & 0.16953 & 0.06038 & 0.03619 & 0.02972\\
\hline
\end{tabular}
\end{table}

The expected squared error is approximately \(0.027304+20.234465/m\). The first term is the squared projection error (Appendix~\ref{app:numeric}). High-degree Hermite terms are sensitive to rare training draws. The normalized \(h_8\) has second moment one and fourth moment \(2{,}157{,}759\). At \(m=512\), the five terms \(h_4,\ldots,h_8\) in the first coordinate contribute \(0.00353\) to the realized mean against an expected \(0.00758\). They account for \(0.00405\) of the \(0.00645\) shortfall in Table~\ref{tab:series}.

\section{Discussion}
Under algebraic covariance decay, the fixed-site prediction error has the same order as the root mean squared distance from a test input to an optimal finite codebook. With iid sites, sample averages estimate many orthogonal series coefficients at once. The derivative bounds control the truncation error and determine the gain in the prediction rate. For scalar responses the squared directional derivatives in physical coordinates share a single bound \(L^2\). Once the number of output directions reaches order \(\log m\), the available energy gives the same exponent as for an infinite-dimensional output.

The rates assume known coordinate laws and basis, nonadaptive sites, full responses and a total noise bound uniform in output dimension. The corresponding dimension dependence for label-adaptive queries or coordinatewise white noise with growing total variance remains open. For correlated non-Gaussian inputs, the proof would require replacements for the transported Hermite basis and the independent block angles.

\clearpage
\bibliographystyle{plainnat}
\bibliography{refs}
\clearpage
\appendix
\section{Spectral approximation and estimation}\label{app:upper}
We give details for the product laws of Section~\ref{sec:model}. All norms of coefficients in this appendix are output Hilbert norms. In expressions involving \(q=\infty\) the rank bound is omitted.

\paragraph{Coordinates and coefficients.}
Let \(g=(g_j)_{j\geq1}\) be a sequence of independent standard normals. The sequence \(x(g)=(\sqrt{\lambda_j}T_j(g_j))_{j\geq1}\) has law \(\mu\). Write \(f(g)=F(x(g))\). Since the coordinate distributions are continuous, \(g_j=\Phi^{-1}(H_j(x_j(g)/\sqrt{\lambda_j}))\) almost surely. Univariate normalized Hermite polynomials form a complete orthonormal system under the normal law. For completeness, orthogonality and the norm follow by integrating the product of the generating functions \(\exp(tg-t^2/2)\) and \(\exp(ug-u^2/2)\) and comparing coefficients of \(e^{tu}\). If an \(L^2\) function is orthogonal to the polynomials, its Gaussian-weighted Laplace transform is entire by Cauchy--Schwarz and all its derivatives at zero vanish. Uniqueness of the Fourier transform on the imaginary axis gives completeness. Tensor products are then complete in each finite projection. Conditional expectations on the first \(n\) coordinates converge to \(f\) in \(L^2\), by density of cylinder functions. Applying this argument in an orthonormal basis of the separable output space gives Parseval's identity with Hilbert-valued coefficients.

For \(\nu\in I\) in \eqref{eq:est}, conditional centering gives \(\E[Yh_\nu(g)]=f_\nu\) and
\(\E[\|Y\|^2 h_\nu(g)^2]\leq B^2+\sigma^2\), since \(\E h_\nu^2=1\). Independence gives
\(\E\|\widehat f_\nu-f_\nu\|^2\leq (B^2+\sigma^2)/m\). Parseval yields \eqref{eq:bv}. For conditionally independent noise, first take conditional expectations of the noise cross terms given the inputs.

\paragraph{The two derivative inequalities.}
For every \(j\), and jointly for finite \(q\), we claim
\begin{equation}\label{eq:energy}
 e_j\leq A^2 L^2\lambda_j,\qquad
 \sum_{j\geq1}\lambda_j^{-1} e_j\leq A^2 L^2 q .
\end{equation}
Fix \(n\) input coordinates, project the output onto \(p\) orthonormal coordinates (\(p=q\) is allowed for finite \(q\)), and average over \(g_{>n}\). Denote the resulting \(\R^p\)-valued function by \(u_n\). As a function of \(y=(\sqrt{\lambda_1}g_1,\ldots,\sqrt{\lambda_n}g_n)\), it is \(AL\)-Lipschitz. To see this, use the same tail for both arguments and the inequalities
\[
 \sum_{j\leq n}\lambda_j
  |T_j(y_j/\sqrt{\lambda_j})-T_j(y'_j/\sqrt{\lambda_j})|^2
 \leq A^2\|y-y'\|^2 .
\]
Averaging and projecting preserve the bound. Finite-dimensional Rademacher differentiability therefore gives a Jacobian in \(y\) of operator norm at most \(AL\) almost everywhere. Each column \(j\) of its Jacobian in \(g\) thus has norm at most \(AL\sqrt{\lambda_j}\). Summing squared singular values in physical units gives
\[
       \sum_{j\leq n}\|\partial_{g_j} u_n\|^2/\lambda_j\leq p A^2 L^2
       \qquad\text{almost everywhere}.
\]

Write \(\mathbf e_j\) for the \(j\)-th coordinate vector. Gaussian integration by parts gives
\[
 \E[(\partial_{g_j}u_n)h_{\nu-\mathbf e_j}]
     =\sqrt{\nu_j}\,\E[u_n h_\nu]\qquad (\nu_j\geq1).
\]
Indeed \(t h_{l-1}(t)-h_{l-1}'(t)=\sqrt l\,h_l(t)\) by the generating function. Sections of \(u_n\) along coordinate lines are absolutely continuous, and the Gaussian boundary term vanishes by boundedness. Bessel's inequality now bounds the corresponding sums of \(\nu_j\|\E[u_n h_\nu]\|^2\) by the integrated derivative norms. These coefficients are precisely the first \(p\) output coordinates of \(f_\nu\) when \(\nu\) is supported on the first \(n\) inputs. Let \(n\) increase and project onto successively more output coordinates for the individual column inequalities. Nonnegative summands give \eqref{eq:energy}. This proof does not require an infinite-dimensional Fr\'echet derivative.

\paragraph{Counting and truncation.}
For the weights of Section~\ref{sec:series}, summing \(\exp(k-\sum_j w_j\nu_j)\) over all indices gives
\[
  \log|\cI|\leq k+\sum_{j\geq1}-\log(1-e^{-w_j}).
\]
When \(j\leq k\), \(1-e^{-w_j}\geq w_j/2\). The contribution is bounded by \(k\log 2+\tau\sum_{j\le k}\log(k/j)\le k(\log 2+\tau)\), by integral comparison. For \(j>k\) the summands are bounded by \(e^{-(j/k)^\beta}/(1-e^{-1})\), whose sum is \(O_\beta(k)\) by another integral comparison. This proves the cardinality bound with a finite \(C_0\geq1\). The same split shows \(\sup_j w_j\lambda_j\leq b k^{-\tau}\) and
\[
 \sum_j w_j\lambda_j\leq b k^{1-\tau}
       + b k^{-\beta}\sum_{j>k} j^{\beta-\tau}
 \leq b\big(1+(\tau-\beta-1)^{-1}\big) k^{1-\tau}.
\]
Insert \eqref{eq:energy} into the omitted-coefficient inequality of Section~\ref{sec:series} and add \eqref{eq:bv} to obtain Proposition~\ref{prop:upper}. With the stated integer choice of \(k\), the variance term is \(O(m^{-1/2})\) uniformly in \(q\), smaller than \(k^{-(\tau+1)}\). Jensen's inequality gives the same upper rate for expected \(L^2\) norm.

\section{A tensor prior for random designs}\label{app:lower}
\subsection{Local control of its derivative}
For \(v\) in \eqref{eq:tensor}, write \(v_j\) for its first derivative in coordinate \(j\), and \(v_{ij}\), \(i<j\), for a tensor with both those factors differentiated. At each position \(t\), \(v\), the \(v_j\)'s and the \(v_{ij}\)'s are orthonormal. The second derivative in coordinate \(j\) twice is \(-v\). Hence
\[
 D^2 v(t)[u,w]=-\langle u,w\rangle v(t)
          +\sum_{i<j}(u_i w_j+u_j w_i)v_{ij}(t).
\]
For unit \(u,w\) its squared norm is at most \(1+2\sum_{i\ne j}u_i^2 w_j^2\leq3\). Consequently \(\|Dv(t)\|_{\op}=1\) and \(\|Dv(t)-Dv(t')\|_{\op}\leq\sqrt3\|t-t'\|\) for every pair, with constants independent of the tensor dimension.

Fix a center \(t_0\) in angle space. For \(\|y-t_0\|\leq1\), \(b\in S^{k-1}\), \(c\in S^{d-1}\), the real process
\[
      W_{y,b,c}=\langle c,G Dv(y)b\rangle
\]
is centered Gaussian, with variance one. The standard deviation of an increment is the Frobenius norm of the difference of the two rank-one coefficient matrices \(c (Dv(y)b)^\top\). It is bounded by
\(\sqrt3\|y-y'\|+\|b-b'\|+\|c-c'\|\) by the derivative estimates. We show that for a numerical \(K\),
\begin{equation}\label{eq:local}
  \mathbb P\!\left\{\sup_{\|y-t_0\|\leq1}\|G Dv(y)\|_{\op}
                       >K\sqrt k\right\}\leq e^{-8k}.
\end{equation}

Here are details of the net bound. At level \(l\geq0\) take Euclidean \(2^{-l}\)-nets inside the ball and the two spheres. Each factor in dimension \(p\) needs at most \((1+2^{l+1})^p\) points, by packing disjoint balls of half the net radius. The product \(N_l\) has \(\log |N_l|\leq C_2 k(l+1)\), since \(d\leq k\). Approximate every index by one point at each level. Between levels \(l-1\) and \(l\), \(l\geq1\), the component distances in the resulting pair are at most \(3\,2^{-l}\). For such pairs the increment has standard deviation at most \(C_3\,2^{-l}\). There are at most \(|N_l||N_{l-1}|\) pairs. The normal tail inequality and a union bound show that, with failure probability at most \(e^{-12 k(l+1)}\), all these increments have absolute value at most \(C_4 2^{-l}\sqrt{k(l+1)}\). Choose \(C_4\) large enough to absorb \(2C_2 k(l+1)\) and the two-sided tail factor. At level zero, enlarging the constant bounds all values by \(C_4\sqrt{k}\) with failure probability at most \(e^{-12k}\). The sample paths are continuous (the matrix is finite). Telescoping and summing the thresholds and failure probabilities gives \eqref{eq:local}.

\paragraph{Proof of Lemma~\ref{lem:repair}.}
Let \(O_G=\{y:\|G Dv(y)\|_{\op}>K\sqrt k\}\), an open set, and set
\[
  h_G(t)=(1\wedge\dist(t,O_G))\,\pi(Gv(t)),
\]
with factor one if \(O_G\) is empty. The map is jointly measurable since distance to an open set can be computed over its rational points, with membership given by a continuous matrix norm. If the open set misses the unit ball around \(t\), the factor is one, giving the probability claim by \eqref{eq:local}.

Along any line segment parametrized at unit speed, the factor and the projected smooth map are Lipschitz on the segment, hence absolutely continuous. On its intersection with \(O_G\) the product is zero. Elsewhere the derivative of the projected map along the segment, wherever it exists, has norm at most \(K\sqrt k\) by nonexpansiveness of radial projection and differentiability of \(Gv\). The distance factor has derivative of magnitude at most one. The product thus has speed at most \(K\sqrt k+8\sqrt d\) almost everywhere, including points of the boundary where the derivatives exist. Integration along the segment proves the Lipschitz bound. The norm bound follows from projection. \hfill\(\square\)

\subsection{Information remaining after observing the labels}
The \(k\) angles used in the physical input space are
\[
 t_\ell(x)=2\pi H_{k+\ell}(x_{k+\ell}/\sqrt{\lambda_{k+\ell}}),
       \qquad 1\leq\ell\leq k.
\]
Their joint test law is uniform on the cube, and \(\Lip(t)\leq 2\pi M (2k)^{\tau/2}/\sqrt a\). At the ends of a bounded support, these formulas give valid angles even for queries outside that support. Orthogonality of sine and cosine under a uniform angle gives \(\E vv^\top=I_D/D\) by independence, proving \eqref{eq:unseen}. Embed \(\R^d\) isometrically in \(\cY\). For a sufficiently small fixed \(c_0>0\), write
\[
          \rho=c_0 k^{-(\tau+1)/2},
          \qquad F_G(x)=\rho\, h_G(t(x)).
\]
Lemma~\ref{lem:repair} and the Lipschitz estimate for \(t\) give \(\Lip(F_G)\leq L\). Its supremum norm is at most \(8\rho\sqrt d\leq 8 c_0 k^{-\tau/2}\leq B\) on taking \(c_0\le B/8\). Every matrix thus gives an admissible target, including matrices of arbitrarily large norm.

It remains to show that any estimator of \(h_G\) has root mean squared error at least a constant times \(\sqrt d\). We use units before multiplication by \(\rho\). Given exact labels, one can simulate the additive noise model by drawing independent errors from its noise law. A lower bound with noiseless data therefore applies. One may allow independent randomization in all the experiments below. Project any estimator onto the embedded ball of radius \(R=8\sqrt d\) pointwise. This can only decrease either loss for this prior.

Draw the entire design independently of \(G\), and give an oracle its inputs and \(Gv_i=Gv(t(X_i))\) for each site. Conditional on the inputs, these are linear observations of independent standard Gaussian rows. If \(P\) projects onto the span of the \(v_i\), the conditional mean of each row is its projection and its residual covariance is \(I-P\). An independent test input has the original test law after conditioning on this design. The conditional integrated squared error of any oracle predictor of the raw test response \(g_* = Gv(t(X_*))\) is therefore at least
\(d(1-\operatorname{rank}P/D)\), by \eqref{eq:unseen}. This includes predictors using the entire physical inputs, since they are independent of \(G\).

Use any projected estimator for the \(h_G\) experiment twice, with common internal randomness. Write \(\widehat h\) for its prediction with the true training labels and \(\widetilde h\) for its prediction with labels \(\pi(Gv_i)\) computed by the oracle. Outside an event of probability at most \(m\delta\), \(\delta=e^{-8k}\), the two training sets coincide. Indeed Lemma~\ref{lem:repair} applies conditional on each site, and the sites need not be mutually independent. With \(\|\cdot\|_2\) denoting the joint root second moment at the test input, we obtain
\[
 \|\widetilde h-\widehat h\|_2\leq 2R\sqrt{m\delta},
 \qquad \|h_G(t(X_*))-\pi(g_*)\|_2\leq R\sqrt\delta.
\]
At every test point \(g_*\) is marginally a standard normal \(d\)-vector over \(G\). Thus
\[
  \E\|\pi(g_*)-g_*\|^2
   \leq \E\|g_*\|^4/R^2=d(d+2)/R^2\leq 3d/64 .
\]
The oracle bound applies to \(\widetilde h\). By the triangle inequality,
\[
 \|\widehat h-h_G(t(X_*))\|_2
 \geq \sqrt{d(1-m/D)}-2R\sqrt{m\delta}-R\sqrt\delta-\sqrt{3d}/8.
\]
For \(k=\lceil\log_2(8m)\rceil\), \(m/D\leq1/8\) and the right side exceeds \(\sqrt d/2\) for all sufficiently large \(m\). The supremum squared risk bounds the prior average from above. Restoring units gives squared minimax error at least \(\rho^2d/4\). For the expected-norm loss, both the projected estimate and the truth are bounded by \(\rho R\). Their \(L^2(\mu)\) distance \(Z\) obeys \(Z^2\leq 2\rho R Z\), which yields the order \(\rho\sqrt d\) for the lower bound on \(\E Z\). This proves Proposition~\ref{prop:lower}. The iid upper construction is admissible in the optimized random-design problem, completing both random-design conclusions of Theorem~\ref{th:main}.

\section{A geometric proof of the scalar lower bound}\label{sec:scalar}
This section gives a second derivation of the scalar lower bound of Section~\ref{sec:lower}. One can assign independent signs to many small regions of angle space if, on a set of test mass bounded away from zero, the distance to their boundaries is large enough. Axis-aligned cubes have small margins in high dimension. We use randomly centered balls on the flat torus. Their volume comparison gives the needed margin directly and also accounts for test points outside all the regions.

Normalize the block angles by \(2\pi\) to obtain the uniform law on the unit torus \(\mathbb T^k\), with the Euclidean quotient distance. Write \(p(u)\) for the mass of a ball of radius \(u\). For \(0<v<u\), scaling the intersection of the centered fundamental cube and the Euclidean ball towards zero gives
\[
                    p(v)\geq (v/u)^k p(u).
\]
Let \(r=c_1\sqrt{k}\) for a sufficiently small numerical \(c_1>0\), and set \(h=r/k\), \(p=p(r)\), \(N=\lceil 1/p\rceil\). The Euclidean ball volume bound gives \(p\leq 8^{-k}\). Scatter \(N\) independent uniform centers on the torus. For each center \(z_i\) define
\[
 b_i(t)=\min\left\{h,\ (r-\dist(t,z_i))_+,
                    \min_{j\ne i}(\dist(t,z_j)-r)_+\right\}.
\]
The bump is supported in its own closed ball and vanishes inside all the other balls. Each bump is 1-Lipschitz. For independent fair signs \(\epsilon_i\), the function \(\sum_i\epsilon_i b_i\) is bounded by \(h\) and is 2-Lipschitz because it equals the difference of the maxima over the positive and negative bumps, with zero added to each maximum.

A test point has height \(h\) in bump \(i\) whenever the \(i\)-th center is within \(r-h\) and all others are beyond \(r+h\). These events are disjoint. Averaging over the centers, their combined probability is
\[
          Np(r-h)\{1-p(r+h)\}^{N-1}\geq c_2
\]
for a universal \(c_2>0\) and \(k\geq2\). Indeed \(p(r-h)\geq p/4\), \(p(r+h)\leq e p\), and \(N-1\leq 1/p\). Even if the learner knows the centers, it cannot recover the sign of a bump whose ball contains no training site. For an arbitrary fixed list of \(m\) sites, the expected test mass lost by removing all balls containing a site is at most \(Nmp^2\). Each center has probability at most \(mp\) of being within radius \(r\) of any training point, and its ball has test mass \(p\). The bound also holds after averaging any design independent of the centers.

For \(k=\lceil\log_2(8m)\rceil\), the expected test mass lost to visited balls tends to zero. Given the centers, sites and signs of all visited balls, each unvisited sign is still fair. Even with noiseless observations, the prior-averaged squared error is therefore at least \(c_2 h^2/2\) for large \(m\). Multiplying the signed bumps by \(c_3 k^{-\tau/2}\) compensates for the \(O(k^{\tau/2})\) Lipschitz constant of the map to the torus. After rescaling, the uniform height bound and the lower bound on root error under the prior are both of order \(k^{-(\tau+1)/2}\). As in Appendix~\ref{app:lower}, projecting predictions pointwise onto the common interval of possible values transfers the bound to expected \(L^2\) loss. The factor \(k^{-1/2}\) comes from the margin \(h\) at the boundary of a ball. The tensor argument gives the additional factor \(\sqrt{q\wedge k}\) for vector responses.

\section{Geometry of deterministic observations}\label{app:fixed}
\paragraph{Lower bound in Proposition~\ref{prop:fixed}.}
The distribution of each standardized input has a density bounded by \(M\) since its distribution function is \(M\)-Lipschitz. In the block from \(k+1\) to \(2k\), the joint density in physical coordinates is at most \((M(2k)^{\tau/2}/\sqrt a)^k\). The volume of a \(k\)-ball of radius \(r\) is at most \((\sqrt{2\pi e}\,r/\sqrt k)^k\), by integrating the standard Gaussian density over the ball of radius \(\sqrt{k}\) and rescaling. Consequently any physical ball of radius \(c k^{(1-\tau)/2}\) has test mass at most \(2^{-k}\) for sufficiently small fixed \(c\), since coordinate projection maps the physical ball into a block ball of the same radius. Choose \(k=\lceil\log_2(2m)\rceil\) and sum this estimate over the sites. For \(f_S\) in Section~\ref{sec:fixed}, it follows that \(\|f_S\|_\mu\geq 2^{-1/2}\min\{B,c Lk^{(1-\tau)/2}\}\). The data laws under \(\pm f_S\) along any unit output direction are identical. By the triangle inequality their maximum expected-norm loss is at least \(\|f_S\|_\mu\). The same estimate applies to the root second moment.

\paragraph{Product quantizer.}
For any \(N\geq2\), a standard normal coordinate can be quantized with \(N\) representatives and mean squared error at most \(C/N\). For \(N\geq3\), use equally spaced points including both endpoints of \([-r,r]\), \(r=\sqrt{4\log N}\), and nearest-point assignment. Interior squared error is at most \(r^2/(N-1)^2\). For \(Z\) standard normal the tails contribute at most \(\E[Z^2\mathbf{1}_{\{|Z|>r\}}]\leq C(r+1)e^{-r^2/2}\), by integration by parts. Both bounds are \(O(1/N)\). For one or two representatives the single point zero gives a bound with a larger constant. Applying \(T_j\) to the representatives and then scaling by \(\sqrt{\lambda_j}\) gives squared distortion at most \(CA^2\lambda_j/N\) using this assignment, hence also under nearest-point assignment.

Use \(N_j=\lceil(k/j)^\tau\rceil\) for \(j\leq k\), and zero for all later physical coordinates. The product code \(S\) obeys
\[
 \log|S|\leq k\log 2+\tau\sum_{j\le k}\log(k/j)\leq (\tau+\log 2)k .
\]
Each active coordinate contributes \(O(k^{-\tau})\) to squared distortion, and the omitted tail contributes \(\sum_{j>k}\lambda_j\leq b k^{1-\tau}/(\tau-1)\). Take \(k=\lfloor (\log m)/(2(\tau+\log 2))\rfloor\) for large \(m\). This proves the second claim in Proposition~\ref{prop:fixed}. Assign equal numbers of replicates to each point using the integer part, ignoring spare observations. Conditional on the test input the estimation error at the chosen site is centered, so the cross term with the fixed approximation error vanishes. The risk bound in Section~\ref{sec:fixed} follows for either loss. This completes the proof of Theorem~\ref{th:main}.

\section{Exact risks for the illustration}\label{app:numeric}
In the noiseless experiment of Section~\ref{sec:num} let \(S_m=\sum_{i=1}^m v_i v_i^\top\) and let \(P\) project onto its range. Interpolation specifies the action on the range of \(S_m\). Setting the action to zero on its orthogonal complement gives the unique minimum-Frobenius-norm interpolant \(a_k U P\). For uniform independent angles the feature span has rank \(m\) almost surely when \(m\leq D\). Indeed the grid with angles in \(\{0,\pi/2\}^k\) gives the standard tensor basis. Some \(m\)-by-\(m\) minor of the sampled feature matrix is thus a nonzero trigonometric polynomial. Its zero set has measure zero. Indeed, expand in the last variable. A nonzero coefficient vanishes only on a null set by induction on dimension, and outside that set the univariate trigonometric polynomial has finitely many roots per period. Equation~\eqref{eq:unseen} gives the conditional risk for interpolation.

For comparison, the unshrunk moment estimate of the matrix is \(a_k U D S_m/m\). Since \(\|v_i\|=1\), \(\tr S_m=m\). For \(i\ne j\), independence and isotropy give \(\E\langle v_i,v_j\rangle^2=1/D\). Hence \(\E\tr S_m^2=m+m(m-1)/D\). The relative integrated squared error with a scalar shrinkage multiplier \(b_0\), averaged over the training inputs, is
\[
 \frac1D\E\norm{b_0 D S_m/m-I_D}_{\HS}^2
   =(1-b_0)^2+b_0^2(D-1)/m.
\]
Minimization gives \(b_0=m/(m+D-1)\) and the second risk formula in Section~\ref{sec:num}. All samples in each replicate are fresh except that nested training prefixes and the same test inputs are shared across the two methods and sample sizes. Monte Carlo standard errors use the independent replicate means.

\paragraph{Exact test error for the noisy example.}
For \(Z\) standard normal, the generating function of \(h_n\) gives \(\E[e^{iZ}h_n(Z)]=e^{-1/2}i^n/\sqrt{n!}\). Thus in output coordinate \(j\) the nonzero Hermite coefficients are at \(\nu=n\mathbf e_j\) for positive odd \(n\), with value \(\sqrt{\lambda_j}e^{-1/2}(-1)^{(n-1)/2}/\sqrt{n!}\). The integrated energy is \(\|F\|_\mu^2=(1-e^{-2})\sum_{j=1}^4\lambda_j/2\). Subtracting the sum of the squared retained coefficients gives the projection error in Table~\ref{tab:series}. In each replication we add \(\sum_{\nu\in\cI}\|\widehat f_\nu-f_\nu\|^2\) to this deterministic quantity. The known coefficients enter only the evaluation. The fits use the observed noisy responses and the transformed inputs in \eqref{eq:est}.

To average over training sets, let \(V_\nu=\E[\|Y\|^2 h_\nu(g)^2]-\|f_\nu\|^2\). Independence of the observations gives \(\E\|\widehat f_\nu-f_\nu\|^2=V_\nu/m\). Independence across input coordinates, unit normalization of the Hermite factors, and total noise variance \(0.04\) give
\[
 V_\nu=0.04+\sum_{j=1}^4\lambda_j\frac{1-e^{-2}L_{\nu_j}(4)}{2}-\|f_\nu\|^2,
\]
where \(L_n\) is the ordinary Laguerre polynomial. To evaluate the sine moment, use the Gaussian generating function
\[
 \E\big[e^{2iZ} e^{tZ-t^2/2} e^{uZ-u^2/2}\big]=e^{-2}e^{tu+2i(t+u)}.
\]
Comparing coefficients of \(t^n u^n\) and multiplying by \(n!\) gives
\[
  \E[e^{2iZ}h_n(Z)^2]=e^{-2}\sum_{r=0}^n\binom nr\frac{(-4)^r}{r!}=e^{-2}L_n(4).
\]
Taking real parts and using \(\sin^2 Z=(1-\cos(2Z))/2\) yields \(V_\nu\) above. The 28 variances sum to \(20.23446459899\). Dividing by \(m\) and adding the projection error of \(0.02730399493\) gives the expected risk, up to rounding.

\end{document}